\documentclass[11pt]{article}
\usepackage{authblk}
\usepackage{amsmath, amssymb, amsthm, mathtools}
\usepackage[letterpaper,margin=1in]{geometry}
\usepackage{setspace}
\usepackage{graphicx}

\usepackage{booktabs}
\usepackage{xcolor}
\usepackage{tikz}
\usetikzlibrary{arrows.meta}
\usepackage{enumitem}
\usepackage{etoolbox}
\usepackage{comment}

\usepackage{hyperref}

\setlist{itemsep=2pt,topsep=3pt}

\newtheorem{theorem}{Theorem}[section]
\newtheorem{proposition}[theorem]{Proposition}
\newtheorem{lemma}[theorem]{Lemma}
\newtheorem{corollary}[theorem]{Corollary}

\newtheorem{problem}[theorem]{Problem}
\theoremstyle{definition}
\newtheorem{definition}[theorem]{Definition}

\newcommand{\F}{\mathbb F}
\newcommand{\C}{\mathbb C}
\newcommand{\Z}{\mathbb Z}
\newcommand{\R}{\mathbb R}
\newcommand{\Q}{\mathcal Q}
\newcommand{\Lam}{\Lambda}
\newcommand{\Eps}{\mathcal E}

\newcommand{\rank}{\operatorname{rank}}
\newcommand{\Cay}{\operatorname{Cay}}
\newcommand{\ev}{\operatorname{ev}}
\newcommand{\Rs}{R^{*}}
\newcommand{\Gh}{\widehat G}

\newcommand{\cit}[2][]{\textup{\if\relax\detokenize{#1}\relax\cite{#2}\else\cite[#1]{#2}\fi}}
\newcommand{\arxiv}[1]{\href{https://arxiv.org/abs/#1}{arXiv:#1}}

\title{The pseudorandomness threshold for the triangle removal lemma and Roth's theorem from discrete Knapp caps}
\author{Hi\d{\^e}p H\`{a}n \thanks{Hi\d{\^e}p H\`an was supported by the ANID Regular grant 1231599 and by ANID Basal Grant CMM FB210005.}}
\affil{Universidad de Santiago de Chile,  Las Sophoras, 173, Santiago, Chile\\ \texttt{hiep.han@usach.cl}}

\date{}

\begin{document}
\maketitle
\vspace{-.2cm}
\begin{abstract}
For $n=q^{5}$, $q$ an odd prime power, we construct a set $\Lam\subseteq\F_q^{5}$ of size $d\sim n^{4/5}$ whose non-trivial Fourier coefficients are bounded by $\lambda=\Theta(\sqrt d)=\Theta(d^{3}/n^{2})$, and a subset $\Eps\subset\Lam$ which contains at most $d^{3}/n^{1+1/5}$ three-term arithmetic progressions but cannot be made progression-free by deleting $o(d)$ elements.
Moreover, $\Gamma=\Cay(\F_q^{5},\Lam)$ is an $(n,d,\lambda)$-graph and its subgraph $G=\Cay(\F_q^{5},\Eps)$ has at most $d^{3}/n^{1/5}$ triangles but cannot be made triangle-free by deleting $o(nd)$ edges.


This shows that the condition $\lambda=o(d^{3}/n^{2})$ in the sparse triangle removal lemma in pseudorandom graphs of Kohayakawa, R\"odl, Schacht and Skokan, and in the robust version of Roth's theorem it implies, is best possible.  
It settles a question of these authors and confirms a conjecture of Conlon, Fox and Zhao.
The construction is a discrete analogue of Knapp's cap for the Stein--Tomas restriction estimate for the sphere.
\end{abstract}
\leftskip9.7cm\relax
\rightskip0.3cm\relax
{\it\scriptsize{Thiago, Felix und H\d{a}nh gewidmet  -- f\"ur  eure Zuneigung und euren Rückhalt der letzten 4 Jahre}}

\leftskip0cm\relax
\rightskip0cm\relax

\vspace{-0.3cm}
\section{Introduction}\label{sec:intro}

Over the last three decades the topic of \emph{transference} has proven to be a fruitful line of research.  Roughly speaking, it concerns the extent to which an extremal result for a dense host carries over to a sparse but well-behaved host. Prominent examples are the result of Green \cit{G05} that every subset of the primes of positive relative density contains a three-term arithmetic progression, and its extension to progressions of every finite length by Green and Tao \cit{GT}. 
Their proofs transfer the theorems of Roth \cit{Ro} and Szemer\'edi \cit{Sz} to the sparse but well-behaved pseudorandom setting of almost primes in which the primes have positive relative density.

Another very prominent setting concerns subsets $\Lam\subseteq G$ of finite abelian groups $G$ of small \emph{linear bias}
$\lambda(\Lam)=\max_{\eta\ne\widehat0}|\widehat\Lam(\eta)|$,
the largest modulus of a non-trivial Fourier coefficient of $\Lam$, a notion of pseudorandomness dating back to the classical work of Roth \cit{Ro52,Ro}. 
The corresponding transference problem for Roth's theorem in this setting asks how small the linear bias of a sparse set $\Lam$ must be so that (the robust version of) Roth's theorem holds relative to~$\Lam$, i.e., so that every subset of $\Lam$ of positive relative density contains a positive proportion of the three-term arithmetic progressions of $\Lam$. 
Of course, it requires that $\Lambda$ contains many three-term arithmetic progressions  itself which is easily seen to occur  when $\lambda(\Lam)\le c\,p^{2}|G|$ for sufficiently small $c>0$, where $p=|\Lambda|/|G|$.
Concerning Roth's property Kohayakawa, R\"odl, Schacht and Skokan \cit{KRSS} prove that the following stronger condition is sufficient.
\begin{theorem}[\cit{KRSS}]\label{thm:Roth}
For every $\alpha>0$ there exist $c>0$ and $\delta>0$ such that the following holds. If $G$ is an abelian group of odd order $N$ and $\Lam\subseteq G$ is a set with $|\Lam|=pN$ and linear bias
\begin{align}\label{eq:Roth}
\lambda(\Lam)\le c\,p^{3}N,
\end{align}
then every subset $A\subseteq\Lam$ with $|A|\ge\alpha|\Lam|$ contains at least $\delta p^{3}N^{2}$ three-term arithmetic progressions, i.e., triples $(x,x+h,x+2h)\in A^{3}$ with $x,h\in G$.\qed
\end{theorem}

Their result is proven  via a sparse version of  Ruzsa--Szemer\'edi's  triangle removal lemma \cit{RS}  for relatively dense subgraphs of pseudorandom graphs,
 quantified in terms of jumbledness.
A graph $\Gamma=(V,E)$ is \emph{$(p,\beta)$-jumbled} if
\[
\big|e(X)-p\tbinom{|X|}2\big|\le\beta{|X|}\qquad\text{for all }X\subseteq V.
\]
In this language, the sparse triangle removal lemma of~\cite{KRSS} reads as follows.
\begin{theorem}[\cite{KRSS}]\label{thm:KRSS}
For every $\varepsilon>0$ there exist $\delta>0$ and $c>0$ such that the following holds. If $\Gamma$ is a $(p,\beta)$-jumbled graph on $n$ vertices with $\beta\le cp^{3}n$, then every subgraph of $\Gamma$ which contains at most $\delta p^{3}n^{3}$ triangles can be made triangle-free by deleting at most $\varepsilon pn^{2}$ edges.\qed
\end{theorem}
Roth  theorem then easily follows from this result  since the linear bias condition~\eqref{eq:Roth} becomes the condition $\beta= o(p^{3}n)$ in Cayley-type graphs. 
Transference for sparse pseudorandom graphs have since been developed much further, see e.g.
\cite{CFZ,ABSS,ABHKP}. For triangles, however, none of these results surpasses the bound from Theorem~\ref{thm:KRSS}, and it has remained open whether this can be improved. Conlon recently posed this question explicitly.
\begin{problem}[{\cit[Problem~3.3]{Con}}]\label{prob:Con}
Prove or disprove that for every $\varepsilon>0$ there exist $\delta>0$ and $c>0$ such that the following holds. If $\Gamma$ is a $(p,\beta)$-jumbled graph on $n$ vertices with $\beta\le cp^{2}n$, then every subgraph of $\Gamma$ which contains at most $\delta p^{3}n^{3}$ triangles can be made triangle-free by deleting at most $\varepsilon pn^{2}$ edges.
\end{problem}
To motivate the exponent of 2 in the jumbledness condition from above (versus the exponent of 3 from Theorem~\ref{thm:KRSS}) recall  Alon's celebrated construction \cit{Alo} of triangle-free $(n,d,\lambda)$-graphs, that is, $d$-regular graphs on $n$ 
vertices all of whose non-trivial eigenvalues have modulus at most~$|\lambda|$, with $d=\Theta(n^{2/3})$ and $\lambda=\Theta(\sqrt d)$. By the expander mixing lemma~\cite{AC} these are triangle-free $(p,\beta)$-jumbled graphs with $p=d/n$ and $\beta=\Theta(p^{2}n)$. So no statement which guarantees a triangle in a subgraph, such as Tur\'an's theorem, Ramsey's theorem or  Removal lemma for triangles, can hold for $\beta=\Theta(p^{2}n)$.
On the other hand,   Tur\'an's theorem and  Ramsey's theorem  for triangles do indeed transfer at  $\beta=o(p^{2}n)$, see~\cite{SSV,CFZ}, while
 the Removal lemma requires $\beta= o(p^{3}n)$ so far and opinions are divided as to where the correct threshold should be.
\medskip

In this  paper we show that the linear bias condition for Theorem~\ref{thm:Roth} and the jumbledness condition for Theorem~\ref{thm:KRSS} are both tight up to a multiplicative constant $c>0$.
In particular, this
disproves the statement in Problem~\ref{prob:Con}, showing that
triangle removal lemma in pseudorandom graphs  requires the exponent of 3 and thus, somewhat surprisingly,  behaves quite differently 
from  problems concerning the existence of triangles, the Tur\'an  and the Ramsey property for triangles. 

\medskip
Let $G$ be a finite abelian group,  for a set $A\subseteq G$  write $A$ for its indicator function. For integers $a,b,c$  a triple $(x,y,z)\in A^{3}$ with $ax+by+cz=0$ is an \emph{$(a,b,c)$-triple} of $A$ and for $f\colon G\to\C$ let
\[
T_{a,b,c}(f)=\sum_{ax+by+cz=0}f(x)\,f(y)\,f(z).
\]
The set $A$ is \emph{$(a,b,c)$-triple-free} if it has no $(a,b,c)$-triple with $x,y,z$ not all equal. The $(1,1,1)$-triples are the \emph{zero-sum triples}, the $(1,-2,1)$-triples are the three-term arithmetic progressions.

\begin{theorem}\label{thm:ap}
Let $q\geq 5$ be an odd prime power and $N=q^{5}$. There are a set $\Lam\subseteq\F_q^{5}$ with $|\Lam|=q^{2}(q^{2}-1)$ and linear bias $\lambda(\Lam)\le2q^{2}+q$, and a subset $A\subseteq\Lam$ of relative density $\alpha=|A|/|\Lam|=\frac{q-1}{2q}$ and linear bias $\lambda(A)\le\frac1{2q}\,|\Lam|$, such that for all integers $a,b,c$ coprime to $q$
\[
T_{a,b,c}(A)\le\frac7q\,\alpha^{3}\,\frac{|\Lam|^{3}}N\qquad\text{whereas}\qquad T_{a,b,c}(\Lam)=\Big(1\pm\frac3q\Big)\,\frac{|\Lam|^{3}}N.
\]
However, $A$ cannot be made $(a,b,c)$-triple-free
by deleting fewer than $|A|/3$ elements.
\end{theorem}

In terms of $N$ and $p$ Theorem~\ref{thm:ap} reads as follows.
\begin{corollary}\label{cor:ap}
For every $N=q^{5}$, $q\ge5$ an odd prime power, there is a set $\Lam\subseteq\F_q^{5}$ with $|\Lam|=pN$, $p=(1+o(1))N^{-1/5}$, $\lambda(\Lam)\le3\sqrt{pN}$ and $\lambda(\Lam)\le3\,p^{3}N$, and a subset $A\subset\Lam$ with the following non-removal property: For all integers $a,b,c$ coprime to $q$ we have \[T_{a,b,c}(\Lam)=(1+o(1))\,p^{3}N^{2} \qquad \text{and} \qquad T_{a,b,c}(A)\le p^{3}N^{2-1/5},\] but $A$ cannot be made $(a,b,c)$-triple-free
by deleting at most $pN/10$ elements. \qed
\end{corollary}

Besides the optimal linear bias condition, the density $p=(1+o(1))\,N^{-1/5}$ of $\Lam$ is also best possible. Indeed, by Parseval's identity the linear bias of every set of density $p$ in an abelian group of order $N$ is at least $\sqrt{p(1-p)N}$, so a linear bias of at most $Cp^{3}N$ forces $p=\Omega(N^{-1/5})$.

Concerning  the Triangle Removal lemma our result reads as follows.
\begin{theorem}\label{thm:intro}
For an odd prime power $q\ge5$ let
\[
n=q^{5},\qquad \Delta=q^{2}(q^{2}-1),\qquad\lambda=2q^{2}+q,\qquad d=\frac{q-1}{2q}\,\Delta.
\]
Then there is an $(n,\Delta,\lambda)$-graph $\Gamma$
and an $(n,d,d/(q-1))$-subgraph  $G\subseteq\Gamma$ with  fewer than $2d^{3}/q$ triangles 
which cannot be made  triangle-free by removing fewer than $nd/6$ edges.
\end{theorem}

In terms of $n$ and the density $p=\Delta/n$ it yields the following.
\begin{corollary}\label{cor:intro}
For every $n=q^5$, $q\ge5$ an odd prime power, there is an $(n,pn,\lambda)$-graph $\Gamma$ with  $p=(1+o(1))n^{-1/5}$,  $\lambda\le3\sqrt{pn}$ and $\lambda\le3\,p^{3}n$, and a subgraph $G\subset \Gamma$ with at most
$p^{3}n^{3-1/5}$ triangles which cannot be made triangle-free by deleting at most $pn^{2}/20$ edges. \qed
\end{corollary}
Again, besides  the optimal  jumbledness condition,
the density $p=(1+o(1))\,n^{-1/5}$ is also best possible, since every $(p,\beta)$-jumbled graph with $p(1-p)\ge1/n$ has $\beta=\Omega(\sqrt{pn})$, thus $\beta\le Cp^{3}n$ forces $p=\Omega(n^{-1/5})$. 

These result will immediately follow from our main construction, Theorem~\ref{thm:main} from Section~\ref{sec:forms}. Theorem~\ref{thm:ap} follows from parts~\ref{main:bias}--\ref{main:triples} and Theorem~\ref{thm:intro} is parts~\ref{main:host}--\ref{main:rem} of Theorem~\ref{thm:main}.

\subsection{Restriction theory and Knapp's example -- the origin of the construction}\label{sec:origin}
Instead of  just presenting the construction without further comment, we explain its harmonic analytical origin  and how we found it. 
Our starting point  is a  somewhat unknown   approach to the  pseudorandom version of Roth's theorem by Green. 
In an unpublished note \cit{G2}, a precursor to his celebrated Roth theorem in the primes~\cite{G05},  Green used a \emph{discrete restriction estimate} in~$\Z_N$ to show  that sets $\Lam\subseteq\Z_N$  of density 
$p=|\Lam|/N$ and linear bias $\lambda(\Lambda)<p^{3}N^{1-o(1)}$ satisfies Roth's theorem. 
Thus, seemingly by accident, this completely different approach essentially yields the same  linear bias condition for the Roth theorem as the combinatorial approach from~\cite{KRSS}, i.e., the restriction method and the regularity method, which have little in common, 
stop at the same threshold $\lambda(\Lambda)\approx p^{3}N$. 

Green's argument is  a discrete version and a straightforward adaptation of  Stein--Tomas \cit{To} restriction estimate of $S^{d-1}\subset\R^d$  to finite groups and
we refer to Theorem~\ref{thm:TS} in Section~\ref{sec:restr} for  the statement of Green's  (unpublished) estimate  and its application to a sparse counting, Proposition~\ref{prop:counting}. 
A proof of Theorem~\ref{thm:TS} can be found in  the work~\cite{AHH2}  of Aigner-Horev and the author,   where  we also applied  the approach to  transfer the  
Furstenberg--S\'ark\"ozy theorem~\cite{Fu,Sar} on two points polynomial configurations.

Returning to our problem, anyone who finds the coincidence of~\cite{G2} and~\cite{KRSS} suspicious will prick up their ears on learning that the Stein--Tomas estimate for $S^{d-1}\subset\R^d$, the origin of Green's argument, cannot be improved!
Its sharpness is witnessed by Knapp's example of a small cap in the sphere (see~\cite{To,Str}). This  immediately suggests  to search for a barrier for Roth's theorem at  Knapp's discrete analog,
which is well known (see, e.g.,~\cite{MT}) and easily seen in~\eqref{eq:restriction} to be a subset~$B$ of a subgroup~$H$ (or any coset of $H$). This cap analog  will be a main ingredient of our construction.
More precisely, we build the host graph $\Gamma$ from the discrete analog of a \emph{cap decomposition}, an extension of Knapp's example to disjoint union of caps, which has been considered in~\cite{Fe71,BCSS,Bou91,BD}, see also~\cite[Section~5]{Gr}.

More concretely, we will provide two constructions. In Theorem~\ref{thm:first}   we consider a suitable abelian group of order $n=M^{2}$ and choose $\Lam$ to be the union of  $M^{2/3}$ subgroups
of order $M$ which pairwise meet only in $0$, with $0$ removed.
We show that $\Lam$ has density $p=|\Lam|/n\approx n^{-1/6}$ and linear bias $\lambda(\Lam)\le p^{3}n$, that is, it is pseudorandom at the right threshold.
Just as Knapp's example does for the sphere, we show that the set $\Lam$ witnesses that the discrete Stein--Tomas theorem, Theorem~\ref{thm:TS}, is tight.
Moreover, $\Lam$ and the corresponding Cayley graph~$\Gamma$, an $(n,pn,\lambda)$-graph with $\lambda=\lambda(\Lam)\leq p^{3}n$, have the \emph{internal non-removal property}: the zero-sum triples of $\Lam$ inside a subgroup, and likewise the triangles of $\Gamma$ inside its cosets, are few, but they cover every element, respectively every edge, many times and cannot be destroyed by deleting few of them. This remains true for a subset of $\Lam$, and the subgraph $G$ it generates, which keeps a constant proportion of these triples at each of its elements.
The only thing missing is control over zero-sum triples, or  triangles,  which cross different caps so that the set/graph  contains few triples/triangles altogether. We do not know how to do at this general setting.

For the specific setting of quadratic forms, however,  this can be achieved. We take $\Lam$ to be the set of the quadratic forms of rank~$2$ in three variables over $\F_q$, $q$ odd. The matrix of such a form has a one-dimensional kernel, a point $P$ of the projective plane, and the forms with the same point $P$ constitute a cap, which lies in a subgroup $\Q_P$ of order $q^{3}$. We call a form of $\Lam$ \emph{elliptic} if it vanishes only on $P$. The key observation is that three elliptic forms with sum zero always belong to the same cap (Lemma~\ref{lem:sign}). Hence the set $\Eps$ of the elliptic forms, which make up about half of every cap, has all its zero-sum triples inside the caps, and the Cayley graph $G$ it generates has all its triangles inside the cosets of the subgroups $\Q_P$. Finally, to reach the lowest possible density $n^{-1/5}$, we restrict both sets to the subgroup $\Q^{0}$ of the forms of trace zero, which has order $q^{5}$, and obtain the sets $\Lam^{0}$ and $\Eps^{0}$. This keeps the caps and the elliptic forms, and it lowers the linear bias to the essentially optimal value $\lambda(\Lam^{0})\approx2\sqrt{|\Lam^{0}|}$.

{\bf Organization.} In Section~\ref{sec:setting} we formalize the connection between the discrete restriction estimate and sparse counting. Section~\ref{sec:first} then contains Theorem~\ref{thm:first}, 
the first construction of a set  showing that the discrete restriction estimate is tight. The corresponding Cayley graph has the internal non-removal property. In Section~\ref{sec:forms} we give the 
main construction, Theorem~\ref{thm:main}. Its proof has three parts: Section~\ref{sec:rank} treats the triples inside a cap, Section~\ref{sec:second} those across caps, and 
Section~\ref{sec:slice} the Fourier coefficients. Section~\ref{sec:concl} contains concluding remarks.

\section{Discrete restriction estimates and sparse counting}\label{sec:setting}

Let $G$ be a finite abelian group of order $N$ and $\Gh$ its dual group.
The Fourier coefficient of $f\colon G\to\C$ at $\eta\in\Gh$ is
$\widehat f(\eta)=\sum_{x\in G}f(x)\overline{\eta(x)}$
and we  write $A$ for the indicator function of  the set $A\subseteq G$, thus $\widehat A(\eta)$ is its transform. Parseval's identity then states $\sum_\eta|\widehat f(\eta)|^{2}=N\sum_x|f(x)|^{2}$. 
For a subgroup $H\le G$ let $H^{\perp}=\{\eta\colon\eta|_H=1\}\leq \widehat G$ be its annihilator. Then $|H^{\perp}|=N/|H|$ and
\begin{equation}\label{eq:coset}
\widehat B(\eta)=|B|\qquad\text{for every }B\subseteq H\text{ and every }\eta\in H^{\perp}.
\end{equation}
For integers $a,b,c$ and $f\colon G\to\C$ we have
\begin{align}\label{eq:Tabc}
T_{a,b,c}(f)=\sum_{ax+by+cz=0}f(x)\,f(y)\,f(z)=\frac1N\sum_{\eta\in\Gh}\widehat f(\eta^{a})\,\widehat f(\eta^{b})\,\widehat f(\eta^{c}).
\end{align}

Throughout, $\Lam\subseteq G$ is a set with $\Lam=-\Lam$ and $0\notin\Lam$, of density $p=|\Lam|/N$, and $\lambda=\lambda(\Lam)$ is its linear bias as. The graph $\Gamma=\Cay(G,\Lam)$ has vertex set $G$ and edges $\{x,x+y\}$, $y\in\Lam$ and its eigenvalues are exactly $\widehat\Lam(\eta)$, $\eta\in\widehat G$, so $\Gamma$ is an $(N,|\Lam|,\lambda)$-graph.


\subsection{Sparse counting from restriction estimates in finite groups}\label{sec:restr}
Restriction theory has a long and rich history in harmonic analysis, starting with the work of Stein in the late 1960s, see \cit{Fe}. Given a curved hypersurface such as the sphere $S^{d-1}\subseteq\R^{d}$ with its surface measure $\mu$, one asks for which exponents $r$ and $s$ the extension estimate $\|(f\,d\mu)^{\wedge}\|_{L^{r}(\R^{d})}\le C\|f\|_{L^{s}(\mu)}$ holds for some $C$ independent of $f$. Stein observed that because of the curvature such an estimate holds with some $r<\infty$, whereas for a hyperplane it fails for every $r<\infty$. For the sphere and $s=2$ the Stein--Tomas theorem \cit{To} gives it for $r\ge2(d+1)/(d-1)$.

The study of discrete analogs goes back to Bourgain \cite{Bou} and has proven to be very useful in many contexts~\cite{G05,GT06,HL,MT}. 
\begin{definition}\label{def:Rs}
For $1\le s\le\infty$ and $1\le r\le\infty$ let $\Rs(s\to r)$ be the least $K$ such that every $f\colon G\to\C$ supported on $\Lam$ satisfies
\[
\frac1{|\Lam|}\Big(\sum_{\eta\in\Gh}|\widehat f(\eta)|^{r}\Big)^{1/r}\le K\,\Big(\frac1{|\Lam|}\sum_{x\in\Lam}|f(x)|^{s}\Big)^{1/s},
\]
with the usual reading as maxima for $s=\infty$ or $r=\infty$.
\end{definition}
Note that by H\"older's inequality $\Rs(s\to r)$ is non-increasing in $s$.
By adapting~\cite{To} Green~\cite{G2} obtains the following estimate (see~\cite{AHH2} for a proof).

\begin{theorem}[discrete Stein--Tomas theorem]\label{thm:TS}
Let $\Lam\subseteq G$ and $2\le r\le\infty$. Then
\[
\Rs(2\to r)^{2}\le1+\Big(\frac{\lambda(\Lam)}{|\Lam|}\Big)^{1-\frac2r}\Big(\frac N{|\Lam|}\Big)^{\frac2r}.
\]
In particular $\Rs(\infty\to3)\le\Rs(2\to3)\le\sqrt2$ as soon as $\lambda(\Lam)\le p^{3}N$.\qed
\end{theorem}

This estimate is best possible up to a constant factor: for the sets $\Lam$ of our two constructions, $\Rs(2\to r)$ is within a constant factor of the bound for every $r\ge2$. In particular, as $N\to\infty$, $\Rs(2\to r)\to\infty$ for every $r<3$, while $\Rs(2\to3)\le2$. 
Moreover, these sets have linear bias $\lambda(\Lam)=\Theta(p^{3}N)$, that is, they lie exactly at the threshold of the removal lemma. 
On the other hand, the restriction estimate can be used for counting as follows.
\begin{proposition}\label{prop:counting}
Let $2\le r<3$ and $K=\Rs(\infty\to r)$, and let $a,b,c$ be integers coprime to $N$. Let $A\subset\Lam $ have relative density $\alpha=|A|/|\Lam|$, let $\varepsilon>0$, and suppose that $|\widehat A(\eta)-\alpha\widehat\Lam(\eta)|\le\varepsilon|\Lam|$ for all $\eta\in\Gh$. Then
\[
\big|T_{a,b,c}(A)-\alpha^{3}\,T_{a,b,c}(\Lam)\big|\le7K^{r}\varepsilon^{3-r}\,|\Lam|^{3}/N .
\]
In particular, if $A=-A$, then the number of triangles of $\Cay(G,A)$ differs from $\alpha^{3}$ times the number of triangles of $\Cay(G,\Lam)$ by at most $\frac76K^{r}\varepsilon^{3-r}|\Lam|^{3}$.
\end{proposition}

\begin{proof}
Let $g=A-\alpha\Lam$, so that $|\widehat g(\eta)|=|\widehat A(\eta)-\alpha\widehat\Lam(\eta)|\le\varepsilon|\Lam|$ for all $\eta$ by assumption. 
By definition of $K$ we have $\|\widehat g\|_r\le K|\Lam|$ and $\|\alpha\widehat\Lam\|_r\le K|\Lam|$, where $\|u\|_r=(\sum_{\eta\in\Gh}|u(\eta)|^{r})^{1/r}$.  By~\eqref{eq:Tabc}, $N\big(T_{a,b,c}(A)-\alpha^{3}T_{a,b,c}(\Lam)\big)$ is a sum of seven terms 
$\sum_\eta u_1(\eta^{a})u_2(\eta^{b})u_3(\eta^{c})$ with $u_i\in\{\alpha\widehat\Lam,\widehat g\}$, each with at least one factor $\widehat g$. 
Let us consider any of these terms, say, with $g=u_1$.
Since $\eta\mapsto\eta^{a},\eta^{b},\eta^{c}$ are bijections of $\Gh$ H\"older's inequality with the exponents $\frac r{r-2},r,r$ then gives for $r>2$, 
\[
\Big|\sum_\eta\widehat g(\eta^a)\,u_2(\eta^b)u_3(\eta^c)\Big|\le\big(\max_\eta|\widehat g|\big)^{3-r}\,\|\widehat g\|_r^{\,r-2}\,\|u_2\|_r\,\|u_3\|_r\le K^{r}\varepsilon^{3-r}|\Lam|^{3},
\]
and for $r=2$ the same holds by the Cauchy--Schwarz inequality. This proves the inequality, and the statement about triangles follows since
the number of triangles in $\Cay(G,A)$ is $\frac N6\,T_{1,1,1}(A)$.
\end{proof}

\section{Cap decompositions and the internal non-removal property}\label{sec:first}
Recall that a \emph{cap} of $\Lam$ is a non-empty subset $B\subseteq\Lam\cap H$ of a subgroup $H\le G$. 
By \eqref{eq:coset} we have $|\widehat B(\eta)|=|B|$ on the $N/|H|$ elements $\eta\in H^{\perp}$, and thus
\[
\frac1{|\Lam|}\Big(\sum_{\eta\in\Gh}|\widehat B(\eta)|^{r}\Big)^{1/r}\geq\frac{|B|}{|\Lam|}\Big(\frac N{|H|}\Big)^{1/r}=\Big(\frac{|B|}{|\Lam|}\Big)^{1/2}\Big(\frac N{|H|}\Big)^{1/r}\Big(\frac1{|\Lam|}\sum_{x\in\Lam}|B(x)|^{2}\Big)^{1/2}.
\]
Thus the cap $B$ witnesses that 
\begin{align}\label{eq:restriction}
\Rs(2\to r)\ \ge\ \Big(\frac{|B|}{|\Lam|}\Big)^{1/2}\Big(\frac N{|H|}\Big)^{1/r}.
\end{align}
We want sets $\Lam$ of small linear bias for which the bound~\eqref{eq:restriction} is still large. A single cap does not suffice, so we take unions of caps.
\begin{definition}\label{def:caps}
Let $H_1,\dots,H_k$ be subgroups of $G$ and let $B_i\subseteq H_i\setminus\{0\}$ be non-empty and pairwise disjoint sets with $B_i=-B_i$. We call $\Lam=B_1\sqcup\dots\sqcup B_k$ a \emph{cap-decomposed set} with the caps $B_1,\dots,B_k$. 
\end{definition}
A zero-sum triple of $\Lam$ is called \emph{internal} if its three members lie in one of the caps, and \emph{transversal} otherwise.
 A triangle of $\Gamma=\Cay(G,\Lam)$ with vertices $u,v,w$ is \emph{internal} (\emph{transversal}) if the zero-sum triple $(v-u,w-v,u-w)$ of its edge differences is internal (transversal). 
Note that the vertices of an internal triangle lie in one coset of some $H_i$. In both constructions below $B_i=\Lam\cap H_i$, and then a transversal triple meets three different caps, since two of its members in $B_i$ would force the third into $\Lam\cap H_i=B_i$.

\begin{theorem}\label{thm:first}
Suppose $G$ is a finite abelian group of order $N=M^{2}$ and   there are $k\leq M$  subgroups $H_1,\dots,H_k$  of order $M\geq 3$ each and such that  $H_i\cap H_j=\{0\}$ for $i\ne j$.
Let $\Lam=\bigsqcup_{i=1}^k(H_i\setminus\{0\})$ be the cap-decomposed set with the caps $H_i\setminus\{0\}$.
Then
\[\lambda(\Lam)=\max(M-k,k)\]
and every edge of $\Gamma=\Cay(G,\Lam)$ lies in $M-2$ internal and in $(k-1)(k-2)$ transversal triangles 
and every set of edges of $\Gamma$ which meets all internal triangles of $\Gamma$ contains at least a third of the edges of $\Gamma$.
Likewise, for every $x\in\Lam$ there are $M-2$ internal and $(k-1)(k-2)$ transversal zero-sum triples $(x,y,z)$ of $\Lam$, and every subset of $\Lam$ which meets all internal zero-sum triples of $\Lam$ contains at least a third of the elements of $\Lam$.
\end{theorem}

\begin{proof}
For $i\neq j$ we have $G=H_i\oplus H_j$ because $H_i\cap H_j=\{0\}$ and $|H_i|\,|H_j|=N$. Further, $H_i^{\perp}\cap H_j^{\perp}=(H_i+H_j)^{\perp}=G^{\perp}=\{\widehat0\}$, so every $\eta\ne\widehat0$ lies in at most one $H_i^{\perp}$.

Since the caps are disjoint we have $\Lam=\sum_iH_i-k\,\boldsymbol 1_{\{0\}}$.
As $\widehat{H_i}(\eta)=M\,H_i^{\perp}(\eta)$ we deduce \[\widehat\Lam(\eta)=M\cdot\#\{i\colon\eta\in H_i^{\perp}\}-k.\] 
Hence the $k(M-1)$ characters in $\bigsqcup_i(H_i^{\perp}\setminus\{\widehat0\})$ give the value $M-k$, and the remaining non-trivial characters give $-k$ and we obtain $\lambda(\Lam)=\max(M-k,k)$.

Let $\{v,v+x\}$ be an edge of $\Gamma$ with $x\in H_\ell\setminus\{0\}$. The triangles through it are given by $\{v,v+x,v+y\}$ with $y,x-y\in\Lam$. In $H_\ell$ there are $M-2$ elements  $y\in H_\ell\setminus\{0,x\}$ each giving an internal triangles, since 
 $x, y-x, -y\in H_\ell\setminus\{0\}$. Every other such $y$ lies in $H_i$ for some $i\ne \ell$, and then $x-y\in H_j$ for some $j\ne \ell,i$. So it gives a transversal triangle. Conversely, for each of the $(k-1)(k-2)$ ordered pairs $(i,j)$ 
 of distinct indices different from $\ell$ there is exactly one such $y$.

 By the count of triangles there are $\frac13e(\Gamma)(M-2)$ internal triangles and every edge lies in $M-2$ of them, so a set $F$ of edges which meets all of them satisfies $|F|(M-2)\ge\frac13e(\Gamma)(M-2)$.

The zero-sum triples $(x,y,z)$ of $\Lam$ with a given first member $x$ are the triples $(x,y-x,-y)$ with $y$ as above, and such a triple is internal if and only if the corresponding triangle is. So there are $M-2$ internal and $(k-1)(k-2)$ transversal ones, and the same holds with $x$ in the second or in the third position. Hence $\Lam$ has $|\Lam|(M-2)$ internal zero-sum triples and every element of $\Lam$ is a member of at most $3(M-2)$ of them, so a subset $X$ of $\Lam$ which meets all of them satisfies $3(M-2)|X|\ge|\Lam|(M-2)$.
\end{proof}

Examples of groups satisfying the conditions of Theorem~\ref{thm:first} include $G=\F_M^{2}$ for a prime power $M\ge3$, with any $k\le M$ of its $M+1$ one-dimensional subspaces as $H_1,\dots,H_k$.

The construction yields a sets and the corresponding graphs  at the desired pseudorandomness threshold and shows that the discrete restriction estimate in Theorem~\ref{thm:TS} is  tight. 
Indeed, if we choose $k= M^{2/3}$, then $\Lam$ is a set with $p=(1+o(1))N^{-1/6}$ and $\lambda(\Lam)\le p^3N$. 
By this choice of $k$ and for $r<3$ the it witnesses, by~\eqref{eq:restriction} applied to the cap $H_1\setminus\{0\}$, that
$\Rs(2\to r)\ge k^{-1/2}M^{1/r}$. This tends to infinity with $M$, whereas $\Rs(2\to3)\le\sqrt2$.

Moreover, the constructed sets/graphs have few internal triples/triangles but cannot be made (internal) triangle-free by removing few elements/edges.
Of course, they still contain many transversal triples/triangles and is therefore not yet what we wish for. There is, however a variant of this construction which avoids transversal triangles all together. This is the object of the next section.

We also note that the pseudorandomness condition can be improved to the essentially optimal  $\lambda=\Theta(\sqrt{pN})$ by intersecting $\Lambda$ with a suitable subspace to make the term $M-k$ in $\lambda(\Lam)=\max(M-k,k)$  smaller.
We will leave the details to the  construction from the next section.

\section{Quadratic forms and the non-removal property}\label{sec:forms}
In this section we introduce the sets $\Lam^{0}$ and $\Eps^{0}$ of quadratic forms, state our main result, Theorem~\ref{thm:main}, and prove it.
Throughout this section, $q$ is an odd prime power and $\F=\F_q$. Let $V$ be a vector space of dimension $k$ over $\F$. A \emph{quadratic form} on $V$ is a function $f\colon V\to\F$  of the form
\[
f(x)=\sum_{1\le i\le j\le k}a_{ij}x_ix_j=x^{T}S_fx\qquad\text{with coefficients }a_{ij}\in\F,
\]
where $S_f$ is the symmetric $k\times k$ matrix with the diagonal entries $a_{ii}$ and the off-diagonal entries $a_{ij}/2$, which exists because $q$ is odd. We need the following two cases.

Let $W=\F^{3}$ and let  $\Q$ denote the quadratic forms on $W$. This
is a group  of order $q^{6}$ under addition, isomorphic to $\F_q^{6}$. The \emph{trace} of $f\in\Q$ is the trace $a_{11}+a_{22}+a_{33}$ of $S_f$. We write~$W^{*}$ for the space of the linear forms $\ell=c_1x_1+c_2x_2+c_3x_3$ on $W$.
 On a two-dimensional vector space~$U$ with coordinates $y,z$ a quadratic form writes $g=ay^{2}+2byz+cz^{2}$, so that $S_g=\left(\begin{smallmatrix}a&b\\b&c\end{smallmatrix}\right)$.
 
 The \emph{rank} of $f$ is the rank of $S_f$ and the subspace $v(f)=\ker S_f$ of $V$ is the \emph{vertex} of $f$. 
A form of rank $2$ is \emph{elliptic} if $f(x)\ne0$ for all $x\in V\setminus v(f)$, and \emph{hyperbolic} otherwise. 
\begin{definition}\label{def:forms}
Let $\Lam\subseteq\Q$ be the set of quadratic forms of rank $2$ on $W$, and $\Eps\subseteq\Lam$ the set of the elliptic ones.
\begin{enumerate}[label=\textup{(\alph*)}]
\item For a \emph{point} $P$, a one-dimensional subspace of $W$, let $\Q_P=\{f\in\Q\colon P\subseteq v(f)\}$ and  $\Lam_P=\Lam\cap\Q_P=\{f\in\Lam\colon v(f)=P\}$. 
\item Let $\Q^{0}=\{f\in\Q\colon a_{11}+a_{22}+a_{33}=0\}$ be the subgroup of the forms of trace zero, which has order $q^{5}$. We write $\Lam^{0}=\Lam\cap\Q^{0}$ and $\Eps^{0}=\Eps\cap\Q^{0}$ for the sets of the forms of rank $2$ and of the elliptic forms in $\Q^{0}$.

\end{enumerate}
\end{definition}

The sets $\Lam$ and $\Eps$ are closed under multiplication by non-zero scalars, so $\Lam=-\Lam$ and $\Eps=-\Eps$. Moreover each $\Q_P$ is a subgroup of $\Q$ and $\Lam=\bigsqcup_P\Lam_P$ with $\Lam_P=-\Lam_P\subseteq \Q_P\setminus\{0\}$, so $\Lam$ is a cap-decomposed set in the sense of Definition~\ref{def:caps} with the $q^{2}+q+1$ \emph{blocks} $\Lam_P$ as caps. A zero-sum triple of $\Lam$ is internal if its members have the same vertex, and transversal otherwise. Since $\Q^{0}$ is a subgroup of $\Q$, the set $\Lam^{0}=\bigsqcup_P(\Lam_P\cap\Q^{0})$ is a cap-decomposed set as well, with caps in the subgroups $\Q_P\cap\Q^{0}$.

The set $\Eps$ contains no transversal zero-sum triple. The reason is that the pencil of conics $\mu_1 f_1+\mu_2 f_2=0$ spanned by two elliptic forms $f_1,f_2$ with different vertices contains no elliptic forms other than the multiples of $f_1$ and $f_2$ (Lemma~\ref{lem:sign}), so that $f_1+f_2\notin\Eps$. Our main result reads as follows.

\begin{theorem}\label{thm:main}
Let $q\ge5$ be an odd prime power, $N=q^{5}$ and $\alpha=\frac{q-1}{2q}$, and let
\[
\Delta=q^{2}(q^{2}-1)\qquad\text{and}\qquad d=\alpha\Delta.
\]
Let $\Q^{0}$ be the group of the quadratic forms in three variables over $\F_q$ of trace zero, which has order $N$, let $\Lam^{0}\subseteq\Q^{0}$ be the set of its forms of rank $2$ and $\Eps^{0}\subseteq\Lam^{0}$ the set of the elliptic ones. 
Let  $a,b,c$ be any integers coprime to $q$.
Then the following holds.
\begin{enumerate}[label=\textup{(\alph*)}]
\item\label{main:bias} $|\Lam^{0}|=\Delta$ and $\lambda(\Lam^{0})\le2q^{2}+q$. Moreover $T_{a,b,c}(\Lam^{0})=\big(1\pm\frac3q\big)\,\Delta^{3}/N$.
\item\label{main:minus} $|\Eps^{0}|=d$ and $\lambda(\Eps^{0})\le\frac1{2q}\Delta$. Moreover $|\widehat\Eps^{0}(\eta)-\alpha\widehat\Lam^{0}(\eta)|\le\frac1{2q}\Delta$ for every  $\eta \in\widehat \Q^{0}$.
\item\label{main:sign} Every $(a,b,c)$-triple of $\Eps^{0}$ is internal, that is, its three members have the same vertex.
\item\label{main:triples} For every point $P$ there is a number $q-2\le t_P\le q^{2}$ such that every $f\in\Eps^{0}$ with vertex $P$ is the sum of two elements of $\Eps^{0}$ in exactly $t_P$ ways. Thus we have 
$T_{a,b,c}(\Eps^{0})\le q^{2}d\leq 7\,d^{3}/(qN)$ and every subset of $\Eps^{0}$ which contains a member of every $(a,b,c)$-triple of $\Eps^{0}$ with $x,y,z$ not all equal has at least $d/3$ elements.
\end{enumerate}
\medskip
Consequently, the Cayley graphs $\Gamma=\Cay(\Q^{0},\Lam^{0})$ and $G=\Cay(\Q^{0},\Eps^{0})$ satisfy the following.
\begin{enumerate}[label=\textup{(\alph*)},resume]
\item\label{main:host}\label{main:reg} $\Gamma$ is an $(N,\Delta,2q^{2}+q)$-graph and $G$ is an $(N,d,\frac1{2q}\Delta)$-graph.
\item\label{main:tri} Every edge of $G$ lies in at least $q-2$ and in at most $q^{2}$ triangles of $G$, thus $G$ has fewer than $2d^{3}/q$ triangles.
\item\label{main:rem} Every set of edges that meets all triangles of $G$ has at least $\frac13e(G)=\frac16Nd$ elements.
\end{enumerate}
\end{theorem}

We note that the condition on the trace is not needed for the failure of the removal property, which holds for the sets $\Eps\subseteq\Lam$ in the full group $\Q$ as well. Its only purpose is to lower the linear bias of the host from $q^{3}$ to the optimal order $\sqrt{|\Lam^{0}|}$, and with it the density from $n^{-1/6}$ to $n^{-1/5}$. See Section~\ref{sec:concl} for the details.

\noindent The proof of Theorem~\ref{thm:main} is organised as follows. In Section~\ref{sec:rank} we describe the groups $\Q_P$ and show that inside a cap all elliptic forms lie in the same number of zero-sum triples. In Section~\ref{sec:second} we show that $\Eps$ has no other zero-sum triples. Section~\ref{sec:slice} determines the Fourier coefficients of~$\Lam$ and $\Eps$ and then those of $\Lam^{0}$ and $\Eps^{0}$, and Section~\ref{sec:main} combines these results.

\subsection{Inside a cap: the groups $\Q_P$}\label{sec:rank}
For a quadratic form $g=ay^{2}+2byz+cz^{2}$ on a two-dimensional vector space let $\delta(g)=b^{2}-ac=-\det S_g$. A change of coordinates multiplies it by a non-zero square.
In particular, whether $\delta(g)$ is zero or a square or not does not depend on the coordinates.

\begin{lemma}\label{lem:HP}
\begin{enumerate}[label=\textup{(\roman*)}]
\item A quadratic form $g$ on a two-dimensional vector space over $\F$ has rank $2$ if and only if $\delta(g)\ne0$, and then it is hyperbolic if $\delta(g)$ is a square and elliptic otherwise.
\item Let $P$ be a point, let $P^{\perp}\subseteq W^{*}$ be the two-dimensional space of the linear forms which vanish on $P$, and let $\ell_1,\ell_2$ be a basis of $P^{\perp}$. Then $\Q_P$ consists of the $q^{3}$ forms
\begin{align}\label{eq:HP}
g=a\ell_1^{2}+2b\ell_1\ell_2+c\ell_2^{2}\qquad\text{with }a,b,c\in\F ,
\end{align}
that is, of the quadratic forms in the two variables $\ell_1$ and $\ell_2$.
Then $g$ has rank $2$ if and only if $\delta(g)\ne0$, and in this case $g$ is hyperbolic if $\delta(g)$ is a square and elliptic otherwise. Moreover $\delta(g)=0$ if and only if $g=u\,\ell^{2}$ for some $u\in\F$ and $\ell\in P^{\perp}$.
\end{enumerate}
\end{lemma}
\begin{proof}
Let $g=ay^{2}+2byz+cz^{2}$. The matrix $S_g$ has the determinant $-\delta(g)$. Let $\delta(g)\ne0$. For $a\ne0$ the zeros of $g$ other than $0$ are the non-zero multiples of the vectors $(y,1)$ with $ay^{2}+2by+c=0$, and this equation has a solution if and only if $4(b^{2}-ac)=4\delta(g)$ is a square. For $a=0$ we have $b\ne0$ and $g=z(2by+cz)$, which is hyperbolic, and $\delta(g)=b^{2}$ is a square. This proves the first part.

For the second part note that after a linear change of the variables we may assume that $\ell_1=x_1$ and $\ell_2=x_2$, so that $P$ is spanned by $e_3=(0,0,1)$. Then $S_fe_3=0$ if and only if $a_{13}=a_{23}=a_{33}=0$, that is, if and only if $f$ is one of the $q^{3}$ forms~\eqref{eq:HP}. For such a form $g$ the matrix $S_g$ has the same rank as $\left(\begin{smallmatrix}a&b\\b&c\end{smallmatrix}\right)$, so $g$ has rank $2$ if and only if $\delta(g)\ne0$. 
In this case the claim on the type of $g$ follows from~the first part, because $g$ depends on $x_1$ and $x_2$ only. If $\delta(g)=0$, then $g=a(\ell_1+\frac ba\ell_2)^{2}$ if $a\ne0$, and $b=0$ and $g=c\,\ell_2^{2}$ if $a=0$. Conversely $\delta(u\,\ell^{2})=0$ for all $u\in\F$ and $\ell\in P^{\perp}$.
\end{proof}

The \emph{quadratic character} of $\F$ is the unique non-trivial homomorphism $\chi\colon\F^{*}\to\{1,-1\}$, that is, $\chi(a)=1$ if $a$ is a square and $\chi(a)=-1$ otherwise. We extend it by $\chi(0)=0$, so that $\chi(ab)=\chi(a)\chi(b)$ for all $a,b\in\F$. The \emph{type} of $f\in\Lam$ is $\sigma(f)=1$ if $f$ is hyperbolic and $\sigma(f)=-1$ if $f$ is elliptic, and we put $\sigma(f)=0$ for $f\in\Q\setminus\Lam$. Recall that a set also denotes its indicator function, so that $\sigma=\Lam-2\,\Eps$ as functions on $\Q$. Lemma~\ref{lem:HP} says that
\begin{align}\label{eq:type}
\sigma(g)=\chi(\delta(g))\qquad\text{for all points $P$ and all }g\in\Q_P .
\end{align}

Geometrically, a form $f\ne0$ defines a conic in the projective plane, the set of the points on which $f$ vanishes. This conic is non-singular if $f$ has rank $3$. It consists of two lines which meet in the point $v(f)$ if $f$ is hyperbolic, and of the single point $v(f)$ if $f$ is elliptic. If $f$ has rank $1$, then $f=c\,\ell^{2}$ for a linear form $\ell$ and some $c\in\F^{*}$, and the conic is the line $\ell=0$ \cit[Theorem~7.2.1 and Table~7.2]{Hir}.

\begin{lemma}\label{lem:regular}
Let $P$ be a point, let $U$ be a subspace of $\Q_P$, and let $\Eps_U=\Eps\cap U$ be the set of the elliptic forms in $U$. If $\Eps_U$ is not empty, then there is a number $t_U$ with $q-2\le t_U<|\Eps_U|$ such that every $g\in\Eps_U$ is the sum of two elements of $\Eps_U$ in exactly $t_U$ ways.
\end{lemma}
\begin{proof}
Fix a basis $\ell_1,\ell_2$ of $P^{\perp}$ and write the elements of $\Q_P$ as in~\eqref{eq:HP}. Then $\delta(g)=b^{2}-ac$ is a quadratic form in the coordinates $a,b,c$ of $g$. So $\delta(ug)=u^{2}\delta(g)$ for $u\in\F$, and
\[
\delta(g,h)=\tfrac12\big(\delta(g+h)-\delta(g)-\delta(h)\big)\qquad(g,h\in\Q_P)
\]
is a symmetric bilinear form with $\delta(g,g)=\delta(g)$. By~\eqref{eq:type} we have $\Eps_U=\{g\in U\colon\chi(\delta(g))=-1\}$. Hence $\Eps_U$ is mapped onto itself by the multiplication with any $u\in\F^{*}$, and also by the reflection
\[
r_w\colon U\to U,\qquad r_w(g)=g-\frac{2\,\delta(g,w)}{\delta(w)}\,w,
\]
for every $w\in U$ with $\delta(w)\ne0$. Indeed, $r_w$ is linear, and $r_w(r_w(g))=g$ and $\delta(r_w(g))=\delta(g)$ for all $g\in U$.

Now let $g,g'\in\Eps_U$. As $\delta(g)$ and $\delta(g')$ are non-squares, there is $s\in\F^{*}$ with $\delta(g')=s^{2}\delta(g)$, and $h=sg$ satisfies $\delta(h)=\delta(g')$. Since $\delta(h-g')+\delta(h+g')=2\delta(h)+2\delta(g')\ne0$, we have $\delta(w)\ne0$ for $w=h-g'$ or for $w=h+g'$. In both cases $2\,\delta(h,w)=\delta(h)+\delta(g')\mp2\,\delta(h,g')=\delta(w)$, hence $r_w(h)=h-w$, which is $g'$ in the first case and $-g'$ in the second. So one of the maps $x\mapsto r_w(sx)$ and $x\mapsto-r_w(sx)$ is a linear bijection of $U$ which maps $\Eps_U$ onto itself and $g$ to $g'$. It maps the pairs $(g_1,g_2)\in\Eps_U^{2}$ with $g_1+g_2=g$ bijectively onto the pairs with sum $g'$. So the number $t_U$ of these pairs does not depend on $g\in\Eps_U$. Finally, $g=ug+(1-u)g$ with $ug,(1-u)g\in\Eps_U$ for the $q-2$ elements $u\in\F\setminus\{0,1\}$, so $t_U\ge q-2$, and $t_U<|\Eps_U|$ because such a pair is determined by $g_1\in\Eps_U$, and $g_1\ne g$.
\end{proof}
\noindent We shall apply the lemma to the subspace $U=\Q_P\cap\Q^{0}$. With a lot more work one can show that~$t_U$ is of quadratic order for this subspace but
the bounds of the lemma suffice for our purposes.

\subsection{Across caps: the sign lemma}\label{sec:second}
Recall that the set $\Lam\subseteq\Q$ of quadratic forms of rank $2$ is a cap-decomposed set whose caps are the blocks $\Lam_P$ of forms with vertex $P$. On its transversal zero-sum triples the type $\sigma$ behaves like a sign, in the following sense.

\begin{lemma}[sign lemma]\label{lem:sign}\label{cor:block}
Let $f_1,f_2,f_3\in\Lam$ and $c_1f_1+c_2f_2+c_3f_3=0$ with $c_1,c_2,c_3\in\F\setminus\{0\}$. Then either $v(f_1)=v(f_2)=v(f_3)$, or the three vertices are distinct and $\sigma(f_1)\sigma(f_2)\sigma(f_3)=1$, that is, an even number of the three forms is elliptic. In particular, three elements of $\Eps$ with $c_1f_1+c_2f_2+c_3f_3=0$ have the same vertex.
\end{lemma}
\begin{proof}
Since $\sigma(cf)=\sigma(f)$ and $v(cf)=v(f)$ for $c\ne0$, we may assume that $c_1=c_2=1$ and $c_3=-1$, that is, $f_3=f_1+f_2$. If two of the three forms have the same vertex $P$, the third lies in $\Q_P$ and has rank $2$, so its vertex is $P$ as well. So let the three vertices be distinct. Choose coordinates with $v(f_1)=\langle e_1\rangle$ and $v(f_2)=\langle e_2\rangle$. By Lemma~\ref{lem:HP} we have $f_1=ax_2^{2}+2bx_2x_3+cx_3^{2}$ and $f_2=a'x_1^{2}+2b'x_1x_3+c'x_3^{2}$, with $\delta_1=b^{2}-ac\ne0$, $\delta_2=b'^{2}-a'c'\ne0$ and $\sigma(f_i)=\chi(\delta_i)$ by~\eqref{eq:type}. The matrix of $f_3$ is $\left(\begin{smallmatrix}a'&0&b'\\0&a&b\\b'&b&c+c'\end{smallmatrix}\right)$, with determinant $-(a'\delta_1+a\delta_2)$. As $f_3$ is singular, $a'\delta_1=-a\delta_2$. If $a\ne0$ then $a'\ne0$, and completing the squares gives $f_3=a'\ell_1^{2}+a\ell_2^{2}$ with $\ell_1=x_1+\frac{b'}{a'}x_3$ and $\ell_2=x_2+\frac bax_3$, because the coefficient of $x_3^{2}$ is $c+c'-\frac{b'^{2}}{a'}-\frac{b^{2}}a=-\frac{a'\delta_1+a\delta_2}{aa'}=0$. So $\sigma(f_3)=\chi(-aa')$ by~\eqref{eq:type}. Then $\sigma(f_1)\sigma(f_2)\sigma(f_3)=\chi\big(\delta_1\cdot(-a'\delta_1/a)\cdot(-aa')\big)=\chi(a'^{2}\delta_1^{2})=1$. If $a=0$ then $a'=0$, and $f_1$, $f_2$ and $f_3$ are all divisible by $x_3$. So they vanish on the plane $x_3=0$ and are hyperbolic, and the product of their types is $1$ again. Finally, the types of three elements of $\Eps$ have the product $-1$, so if $c_1f_1+c_2f_2+c_3f_3=0$ they have the same vertex.
\end{proof}

\subsection{Fourier coefficients of $\Lam$,  $\Eps$ and of $\Lam^{0}$, $\Eps^{0}$}\label{sec:slice}
\subsubsection{The sets $\Lam$ and $\Eps$}\label{sec:fourierfull}
Let $\Q^{*}$ be the space of the linear functionals $\rho\colon\Q\to\F$. It is easily seen that, for some fixed non-trivial additive character $\psi$ of $\F$, the characters of the group $\Q$ are exactly the maps $f\mapsto\psi(\rho(f))$ with $\rho\in\Q^{*}$, and we write $\widehat\varphi(\rho)$ for the Fourier coefficient of a function $\varphi\colon\Q\to\C$ at this character. The functional $\rho=0$ gives the trivial character.

We shall see in Proposition~\ref{prop:spec} that the Fourier coefficients of $\Lam$ and $\Eps$ at a functional $\rho$ depend only on the rank and the type of $\rho$, which we now define.
For a $\rho\in\Q^{*}$ the map
\[
b_\rho(\ell,\ell')=\rho(\ell\ell')\qquad(\ell,\ell'\in W^{*})
\]
is a symmetric bilinear form on $W^{*}$, and we let $B_\rho$ be its matrix in the basis $x_1,x_2,x_3$, that is, $(B_\rho)_{ij}=\rho(x_ix_j)$. Then $\ell\mapsto b_\rho(\ell,\ell)=\rho(\ell^{2})$ is a quadratic form on the three-dimensional space $W^{*}$ with matrix $B_\rho$. We define the \emph{rank} of $\rho$, and for $\rho$ of rank $2$ its type, hyperbolic or elliptic, to be those of the quadratic form $\ell\mapsto b_\rho(\ell,\ell)$. Since the products $x_ix_j$ span $\Q$, the map $\rho\mapsto B_\rho$ is a bijection from $\Q^{*}$ onto the symmetric $3\times3$ matrices, and a direct computation gives (see \cit[(3)]{Schm})
\[
\rho(f)=\operatorname{tr}(S_fB_\rho)\qquad\text{for all }f\in\Q\text{ and }\rho\in\Q^{*}.
\]
 So forms and functionals are both given by symmetric $3\times3$ matrices, paired by the trace. For $x\in W$ the evaluation $\ev_x\colon f\mapsto f(x)$ is a functional with $B_{\ev_x}=xx^{T}$. The functionals of rank at most $1$ are the multiples of the evaluations, and we put
\[
D=\{c\,\ev_x\colon c\in\F,\ x\in W\}=\{\rho\in\Q^{*}\colon\rank\rho\le1\},\qquad|D|=q^{3}.
\]

The Fourier coefficients of the sets of forms of given rank and type were determined by Schmidt \cit[Theorem~3.1]{Schm}. For the set $\Lam$ and for the type $\sigma$ they read as follows.
\begin{proposition}[Schmidt {\cit[Theorem~3.1]{Schm}}]\label{prop:spec}
For $\rho\in\Q^{*}$ the Fourier coefficients of $\Lam$ and $\sigma$ depend only on the rank and type of $\rho$, and they are as follows.
\begin{center}\small\upshape
\begin{tabular}{@{}lccc@{}}\toprule
$\rho$ & cardinality & $\widehat\Lam(\rho)$ & $\widehat\sigma(\rho)$\\\midrule
$0$ & $1$ & $q^{2}(q^{3}-1)$ & $q^{4}-q$\\
rank $1$ & $q^{3}-1$ & $q^{3}-q^{2}$ & $q^{4}-q$\\
rank $2$, hyperbolic & $\frac12q(q+1)(q^{3}-1)$ & $q^{3}-2q^{2}$ & $-q$\\
rank $2$, elliptic & $\frac12q(q-1)(q^{3}-1)$ & $q^{3}$ & $-q$\\
rank $3$ & $q^{2}(q-1)(q^{3}-1)$ & $-q^{2}$ & $-q$\\\bottomrule
\end{tabular}
\end{center}
In particular $\widehat\sigma=q^{4}D-q$.
\end{proposition}
\begin{proof}[Derivation from {\cit[Theorem~3.1]{Schm}}]
For $\varepsilon\in\{1,-1\}$ let $\Lam_{\varepsilon}=\{f\in\Lam\colon\sigma(f)=\varepsilon\}$. So $\Lam_{1}$ is the set of the hyperbolic forms of rank $2$ and $\Lam_{-1}=\Eps$. Then $\Lam=\Lam_{1}+\Lam_{-1}$ and $\sigma=\Lam_{1}-\Lam_{-1}$. Let $a$ and $b$ be the entries of the row of $\rho$ in the columns of $\widehat\Lam(\rho)$ and $\widehat\sigma(\rho)$. It suffices to show that
\[
\widehat{\Lam_{\varepsilon}}(\rho)=\tfrac12\,(a+\varepsilon b)\qquad\text{for }\varepsilon=1\text{ and for }\varepsilon=-1,
\]
because the sum of these two numbers is $a$ and their difference is $b$.

We use the notation of \cit{Schm} with $m=3$. There $\Lam_{\varepsilon}$ is the class $\mathcal Q_{2,\varepsilon}$ of quadratic forms, and the symmetric bilinear form $b_\rho$ lies in the class $\mathcal S_k$, where $k=1$ if $\rho$ has rank $1$, $k=(2,\tau)$ if $\rho$ has rank $2$ and type $\tau$, and $k=3$ if $\rho$ has rank $3$. Here the type $\tau$ is $1$ for a hyperbolic and $-1$ for an elliptic functional. Since $\rho(f)=\operatorname{tr}(S_fB_\rho)$ and the classes are closed under $B\mapsto-B$, the coefficient $\widehat{\Lam_{\varepsilon}}(\rho)$ is the $P$-number $P_{2,\varepsilon}(k)$ of \cit[(11)]{Schm}. By \cit[p.~168]{Schm} we have $P_i(k)=\frac{v_i}{\mu_k}Q_k(i)$, where $v_i=|\mathcal Q_i|$ and $\mu_k=|\mathcal S_k|$. By \cit[Proposition~2.4]{Schm} these numbers are $v_{2,\varepsilon}=\frac12q(q+\varepsilon)(q^{3}-1)$, $\mu_1=q^{3}-1$, $\mu_{2,\tau}=\frac12q(q+\tau)(q^{3}-1)$ and $\mu_3=q^{2}(q-1)(q^{3}-1)$. The $\mu_k$ are the cardinalities in the second column of the table. For $\rho=0$ we have $\widehat{\Lam_{\varepsilon}}(0)=|\Lam_{\varepsilon}|=v_{2,\varepsilon}=\frac12\big(q^{2}(q^{3}-1)+\varepsilon(q^{4}-q)\big)$, as required for the first row. Theorem~3.1 of \cit{Schm} with $m=3$, $\alpha_\varepsilon=\frac12$, $\beta_1=\frac q2$ and the values $F^{(1)}_0=F^{(2)}_0=1$, $F^{(1)}_1=0$, $F^{(2)}_1(0)=q-1$ and $F^{(3)}_1(1)=-1$ gives
\[
Q_1(2,\varepsilon)=\varepsilon q^{2}-1,\qquad Q_{2,\tau}(2,\varepsilon)=\tfrac12q^{2}(q-1-\varepsilon)-\tfrac12\tau q,\qquad Q_3(2,\varepsilon)=-q^{2}(q-1) .
\]
Multiplying by $v_{2,\varepsilon}/\mu_k$ and using $\varepsilon^{2}=\tau^{2}=1$ gives
\begin{align*}
P_{2,\varepsilon}(1)&=\tfrac12q(q+\varepsilon)(\varepsilon q^{2}-1)=\tfrac12\big(q^{3}-q^{2}+\varepsilon(q^{4}-q)\big),\\
P_{2,\varepsilon}(2,\tau)&=\tfrac12q\,\tfrac{q+\varepsilon}{q+\tau}\,\big(q(q-1-\varepsilon)-\tau\big)=\tfrac12\big(q^{3}-(1+\tau)q^{2}-\varepsilon q\big),\\
P_{2,\varepsilon}(3)&=-\tfrac12q(q+\varepsilon)=\tfrac12\big(-q^{2}-\varepsilon q\big).
\end{align*}
For the second line note that $(q+\varepsilon)\big(q(q-1-\varepsilon)-\tau\big)=(q+\tau)\big(q^{2}-(1+\tau)q-\varepsilon\big)$. These three numbers are $\frac12(a+\varepsilon b)$ with the entries $a$ and $b$ of the rows of rank $1$, of rank $2$ and type $\tau$, and of rank $3$.
\end{proof}

\subsubsection{The sets $\Lam^{0}$ and $\Eps^{0}$}\label{sec:fourierzero}
Let $\rho_0\in\Q^{*}$ be the trace, that is, $\rho_0(f)=a_{11}+a_{22}+a_{33}=\operatorname{tr}S_f$. Then $B_{\rho_0}$ is the identity matrix $I$, the functional $\rho_0$ has rank $3$, and $\Q^{0}=\ker\rho_0$. For a function $\varphi\colon\Q\to\C$ we write $\varphi^{0}$ for the function which agrees with $\varphi$ on $\Q^{0}$ and vanishes outside $\Q^{0}$. This is consistent with the notation $\Lam^{0}$ and $\Eps^{0}$, and $\sigma^{0}$ is the type on $\Lam^{0}$.

\begin{lemma}\label{lem:slice}
For every $\varphi\colon\Q\to\C$ and every $\rho\in\Q^{*}$ we have
\[
\widehat\varphi^{0}(\rho)=\frac1q\sum_{s\in\F}\widehat\varphi(\rho+s\rho_0).
\]
Moreover, the characters of the group $\Q^{0}$ are the restrictions of the characters $f\mapsto\psi(\rho(f))$ of~$\Q$, two functionals give the same character of $\Q^{0}$ if and only if they differ by a multiple of $\rho_0$, and $\widehat\varphi^{0}(\rho)$ is the Fourier coefficient of the restriction of $\varphi$ to $\Q^{0}$ at the character given by $\rho$.
\end{lemma}
\begin{proof}
Since $\psi$ is non-trivial, $\frac1q\sum_{s\in\F}\overline{\psi(s\,\rho_0(f))}$ equals $1$ if $\rho_0(f)=0$ and $0$ otherwise. Hence
\[
\widehat\varphi^{0}(\rho)=\sum_{f\in\Q}\varphi(f)\,\overline{\psi(\rho(f))}\cdot\frac1q\sum_{s\in\F}\overline{\psi(s\,\rho_0(f))}=\frac1q\sum_{s\in\F}\widehat\varphi(\rho+s\rho_0).
\]
The characters given by $\rho$ and $\rho'$ agree on $\Q^{0}$ if and only if $\psi$ is trivial on $(\rho-\rho')(\Q^{0})$, which is a subspace of $\F$. As $\psi$ is non-trivial, this means that $\rho-\rho'$ vanishes on $\Q^{0}=\ker\rho_0$, that is, $\rho-\rho'\in\F\rho_0$. So the restrictions are $q^{6}/q=|\Q^{0}|$ different characters of $\Q^{0}$, which are therefore all its characters.
\end{proof}

\begin{lemma}\label{lem:line}
Let $\rho\in\Q^{*}\setminus\F\rho_0$, and let $m$, $h$ and $e$ be the numbers of $s\in\F$ for which $\rho+s\rho_0$ has rank $1$, is hyperbolic of rank $2$, and is elliptic of rank $2$, respectively. Then all other functionals $\rho+s\rho_0$ have rank $3$, and $m\le1$ and $h+e\le3$. Moreover, if $m=1$ then $h+e\le1$, and if $h+e=3$ then $e\in\{0,2\}$.
\end{lemma}
\begin{proof}
No functional $\rho+s\rho_0$ is $0$, and it has rank less than $3$ if and only if $s$ is a root of $\det(B_\rho+sI)$, which is a polynomial of degree $3$ in $s$. If $B=B_\rho+sI$ has rank $1$, then $\det(B+tI)=t^{2}(t+\operatorname{tr}B)$, so $s$ is a root of multiplicity at least $2$. This gives $m+h+e\le3$, $m\le1$, and $h+e\le1$ if $m=1$. Now let $h+e=3$ and let $\rho_i=\rho+s_i\rho_0$, $i=1,2,3$, be the three functionals of rank $2$. Then
\[
(s_2-s_3)\,\rho_1+(s_3-s_1)\,\rho_2+(s_1-s_2)\,\rho_3=0,
\]
and the three coefficients are not $0$. We regard $\rho_1,\rho_2,\rho_3$ as quadratic forms on $W^{*}$, as in the definition of their rank and type. No two of them have the same vertex, because this vertex would lie in the kernel of $B_{\rho_i}-B_{\rho_j}=(s_i-s_j)I$. So by Lemma~\ref{lem:sign}, applied to quadratic forms on $W^{*}$, the product of the types of $\rho_1,\rho_2,\rho_3$ is $1$, that is, an even number of them is elliptic.
\end{proof}

\begin{proposition}\label{prop:fourier}
Let $\Delta=q^{2}(q^{2}-1)$, $\alpha=\frac{q-1}{2q}$ and $d=\alpha\Delta$.
 Then $|\Lam^{0}|=\Delta$ and $\lambda(\Lam^{0})\le2q^{2}+q$, and $|\Eps^{0}|=d$ and $\lambda(\Eps^{0})\le\frac1{2q}\Delta$. Moreover $|\widehat\Eps^{0}(\eta)-\alpha\widehat\Lam^{0}(\eta)|\le\frac1{2q}\Delta$ for every character $\eta$ of $\Q^{0}$.
\end{proposition}
\begin{proof}
By Lemma~\ref{lem:slice} the characters of $\Q^{0}$ correspond to the sets $\rho+\F\rho_0$, and the trivial character corresponds to $\F\rho_0$.

The functionals $s\rho_0$ with $s\ne0$ have rank $3$. So Lemma~\ref{lem:slice} and Proposition~\ref{prop:spec} give $|\Lam^{0}|=\widehat\Lam^{0}(0)=\frac1q\big(q^{2}(q^{3}-1)-(q-1)q^{2}\big)=q^{2}(q^{2}-1)=\Delta$. Now let $\rho\notin\F\rho_0$ and let $m,h,e$ be as in Lemma~\ref{lem:line}. By Proposition~\ref{prop:spec} the number $\widehat\Lam(\rho')+q^{2}$ equals $q^{3}$, $q^{3}-q^{2}$, $q^{3}+q^{2}$ and $0$ if $\rho'$ has rank $1$, is hyperbolic of rank $2$, is elliptic of rank $2$, and has rank $3$, respectively. Hence Lemma~\ref{lem:slice} gives
\begin{align}\label{eq:slicevalue}
\widehat\Lam^{0}(\rho)=-q^{2}+m\,q^{2}+h\,(q^{2}-q)+e\,(q^{2}+q).
\end{align}
By Lemma~\ref{lem:line} this number is at least $-q^{2}$. If $m=1$ it is one of $0$, $q^{2}-q$ and $q^{2}+q$, and if $m=0$ it is largest for $(h,e)=(1,2)$, where it equals $2q^{2}+q$.

By Proposition~\ref{prop:spec} we have $\widehat\sigma=q^{4}D-q$. The difference of two elements of $D$ has rank at most $2$, whereas $s\rho_0$ has rank $3$ for $s\ne0$. So every set $\rho+\F\rho_0$ contains at most one element of $D$, and Lemma~\ref{lem:slice} gives
\begin{align}\label{eq:sigma0}
\widehat\sigma^{0}(\rho)=q^{3}-q\quad\text{if }(\rho+\F\rho_0)\cap D\ne\emptyset,\qquad\text{and}\qquad\widehat\sigma^{0}(\rho)=-q\quad\text{otherwise.}
\end{align}
Since $\Eps^{0}=\frac12(\Lam^{0}-\sigma^{0})$ and $0\in D$, we obtain $|\Eps^{0}|=\frac12\big(q^{4}-q^{2}-q^{3}+q\big)=\frac12q(q-1)(q^{2}-1)=\alpha\Delta=d$. Now let $\rho\notin\F\rho_0$. If $\rho+\F\rho_0$ meets $D$, then $m=1$ in~\eqref{eq:slicevalue}, so $0\le\widehat\Lam^{0}(\rho)\le q^{2}+q$, and $\widehat\Eps^{0}(\rho)=\frac12\big(\widehat\Lam^{0}(\rho)-q^{3}+q\big)$ lies between $-\frac12(q^{3}-q)$ and $0$. Otherwise $\widehat\Eps^{0}(\rho)=\frac12\big(\widehat\Lam^{0}(\rho)+q\big)$ lies between $-\frac12(q^{2}-q)$ and $q^{2}+q$, and $q^{2}+q\le\frac12(q^{3}-q)$ because $q\ge3$. Hence $\lambda(\Eps^{0})\le\frac12q(q^{2}-1)=\frac1{2q}\Delta$. In the same way $\widehat\Eps^{0}-\alpha\widehat\Lam^{0}=\frac1{2q}\widehat\Lam^{0}-\frac12\widehat\sigma^{0}$ vanishes on $\F\rho_0$, it lies between $-\frac12(q^{3}-q)$ and $0$ if $\rho+\F\rho_0$ meets $D$, and between $0$ and $\frac12(3q+1)\le\frac12(q^{3}-q)$ otherwise. So its modulus is at most $\frac1{2q}\Delta$ for all $\rho$.
\end{proof}

\subsection{Proof of the main theorem}\label{sec:main}\label{sec:proofs}
We are now in the position to prove the main theorem, Theorem~\ref{thm:main}.
\begin{proof}[Proof of Theorem~\ref{thm:main}] First note that
\ref{main:bias}, \ref{main:minus} follow from Proposition~\ref{prop:fourier}.
The counting statement of~\ref{main:bias} is a standard consequence of the bound on $\lambda(\Lam^{0})$ by~\eqref{eq:Tabc} together with the Cauchy--Schwarz inequality and Parseval's identity.
 Further, \ref{main:sign} follows from the last statement of Lemma~\ref{lem:sign}, because $\Eps^{0}\subseteq\Eps$ and $a,b,c$ are non-zero elements of $\F$.

We now consider \ref{main:triples}. For a point $P$ let $\Eps^{0}_P=\{f\in \Eps^{0}\colon v(f)=P\}$. If $f\in \Eps^{0}_P\neq\emptyset$ and $f=f_1+f_2$ with $f_1,f_2\in\Eps^{0}$, then $(f_1,f_2,-f)$ is a zero-sum triple of $\Eps^{0}$, so $f_1,f_2\in \Eps^{0}_P$ 
by~\ref{main:sign}. Hence the number $t(f)$ of these representations is the number of pairs $(f_1,f_2)\in (\Eps^{0}_P)^{2}$ with $f=f_1+f_2$.
By Lemma~\ref{lem:regular}, applied to the subspace $U=\Q^{0}_P=\Q_P\cap\Q^{0}$ of $\Q_P$, for which $\Eps_U=\Eps^{0}_P$, this number is the same for all $f\in\Eps^{0}_P$. We denote it by $t_P$, and obtain $q-2\le t_P<|\Eps^{0}_P|$. Moreover $|\Q^{0}_P|=q^{2}$, and hence $t_P<q^{2}$, because $|\Q_P|=q^{3}$ and trace zero is one linear condition, which does not hold on all of $\Q_P$. Indeed, for linear forms $\ell=\sum_ic_ix_i$ and $\ell'=\sum_ic'_ix_i$ in $P^{\perp}$ the product $\ell\ell'\in\Q_P$ has the trace $\sum_ic_ic'_i$, and a two-dimensional subspace of $\F^{3}$ is not orthogonal to itself.
This proves the first statement of~\ref{main:triples}. Further, let $f\in\Eps^{0}_P$. Then $-f\in\Eps^{0}_P$, and a triple $(f_1,f_2,f)$ of elements of $\Eps^{0}$ is a zero-sum triple if and only if $-f=f_1+f_2$. So $f$ is the third member of exactly $t_P$ zero-sum triples of $\Eps^{0}$, and all members of these triples lie in $\Eps^{0}_P$. By symmetry the same holds for the triples with first member $f$ and for those with second member~$f$.

Multiplication by a non-zero element $s$ of $\F$ maps~$\Eps^{0}$ onto itself, because $\Eps$ is invariant under these multiplications and $\Q^{0}$ is a subspace, and it does not change the vertex of a form, because $S_{sf}=sS_f$. So the substitution $(x,y,z)\mapsto(ax,by,cz)$ maps the $(a,b,c)$-triples of $\Eps^{0}$ bijectively onto the zero-sum triples of $\Eps^{0}$, it preserves the vertices, and it carries the above over to the $(a,b,c)$-triples. Every element of $\Eps^{0}_P$ is the first, the second and the third member of exactly $t_P$ of the $(a,b,c)$-triples of $\Eps^{0}$, all of whose members lie in $\Eps^{0}_P$. Hence $T_{a,b,c}(\Eps^{0})=\sum_P|\Eps^{0}_P|\,t_P\le q^{2}d\leq 7\,d^{3}/(qN)$, where the sum is over the points $P$ with $\Eps^{0}_P\ne\emptyset$.  

Finally, the triple $(x,x,x)$ with $x\in\Eps^{0}$ is an $(a,b,c)$-triple if and only if the characteristic of $\F$ divides $a+b+c$. Let $t'_P=t_P-1\geq q-3\geq 2$ in this case and $t'_P=t_P$ otherwise. Then every element of $\Eps^{0}_P$ is the first, the second and the third member of exactly $t'_P$ of the $(a,b,c)$-triples in $(\Eps^{0}_P)^{3}$ with $x,y,z$ not all equal. Hence there are $|\Eps^{0}_P|\,t'_P$ such triples, and every element of $\Eps^{0}_P$ lies in at most $3t'_P$ of them. So a set $X\subseteq\Eps^{0}$ which contains a member of each of them satisfies $|X\cap\Eps^{0}_P|\ge|\Eps^{0}_P|/3$ for every $P$, and therefore $|X|\ge d/3$.

\medskip
We now turn to the properties of $\Gamma=\Cay(\Q^{0},\Lam^{0})$ and $G=\Cay(\Q^{0},\Eps^{0})$. The eigenvalues of these graphs are the Fourier coefficients of $\Lam^{0}$ and of $\Eps^{0}$, so \ref{main:host} follows from \ref{main:bias} and~\ref{main:minus}. The triangles of $G$ through the edge $\{x,x+f\}$ correspond to the representations $f=f_1+f_2$ with $f_1,f_2\in\Eps^{0}$, so every edge lies in at least $q-2$ and in fewer than $q^{2}$ triangles by~\ref{main:triples}, and $G$ has $\frac N6\,T(\Eps^{0})<2d^{3}/q$ triangles  by~\ref{main:triples}, which thus 
yields~\ref{main:tri}. For \ref{main:rem} let $X_P$ be the set of the edges $\{x,x+f\}$ of $G$ with $f\in \Eps^{0}_P$. By \ref{main:sign} for zero-sum triples the three edges of a triangle of $G$ lie in the same set $X_P$, and every edge of $X_P$ lies in exactly $t_P\ge1$ triangles. So a set of edges which meets all triangles contains at least $|X_P|/3$ edges of $X_P$ for every $P$, and hence at least $\frac13e(G)$ edges.
\end{proof}

\section{Concluding remarks}\label{sec:concl}
\emph{Construction without the trace condition.} 
As noted, in the full group $\Q$ of order $q^{6}$, Proposition~\ref{prop:spec} and $\Eps=\frac12(\Lam-\sigma)$ give $|\Lam|=q^{2}(q^{3}-1)$ and $\lambda(\Lam)=q^{3}$, as well as $|\Eps|=\alpha|\Lam|$ and $\lambda(\Eps)\le\frac1{2q}|\Lam|$. So the proof of Theorem~\ref{thm:main}, with Lemma~\ref{lem:regular} applied to $U=\Q_P$, shows that the graphs $\Cay(\Q,\Lam)$ and $\Cay(\Q,\Eps)$ have the properties \ref{main:host}--\ref{main:rem} with $q^{6}$, $|\Lam|$, $|\Eps|$, $q^{3}$ and $|\Eps\cap\Q_P|=\frac12q(q-1)^{2}$ in place of $q^5$, $|\Lam_0|=q^2(q^2-1)$, $|\Eps_0|=\alpha |\Lam_0|$, $2q^{2}+q$ and $q^{2}$. They disprove the statement of Problem~\ref{prob:Con} with a simpler proof, but only at the density $n^{-1/6}$. 

\emph{Restriction constants.} The estimate of Theorem~\ref{thm:TS} is tight for the set $\Lam^{0}$. Indeed,  $q^{3/r-1}\le\Rs(\infty\to r)\le\Rs(2\to r)\le2\,q^{3/r-1}$ for $2\le r\le3$. The upper bound follows from Theorem~\ref{thm:TS} and $\lambda(\Lam^{0})\le2q^{2}+q$. The lower bound holds because the type $\sigma^{0}$ has modulus $1$ on $\Lam^{0}$ and by~\eqref{eq:sigma0} we have $|\widehat\sigma^{0}|=|\Lam^{0}|/q$ at $q^{3}$ characters. 

In an ongoing work we extend the construction of Theorem~\ref{thm:main} and  prove a matching upper bound for all odd cycles.
\vspace{-0.3cm}

\paragraph{Acknowledgement and declaration of AI use} The construction of Theorem~\ref{thm:first} showing sharpness of the discrete Stein-Tomas restriction estimate was known to the author since his work~\cite{AHH2}.
However, it took Claude (Anthropic) to figure out that
transversal triples/triangles can be avoided, leading to the main result.
Claude was also used for many exploratory computations, for drafting and reading proofs,  literature search,  and bibliography verification.
The author posed the problems, chose the lines of attack, and has verified all statements and proofs.

\end{document}